\documentclass[11pt,a4paper,reqno]{amsart}
\usepackage[margin=25mm]{geometry}
\usepackage{amsmath,amssymb,amsthm,array,microtype}
\usepackage[hidelinks,pdfauthor={Tony Newton and Wenkai Yang},pdftitle={A universal formula for the weak-regular zero-sum invariant of cyclic groups}]{hyperref}
\newtheorem{theorem}{Theorem}
\newtheorem{lemma}[theorem]{Lemma}
\newtheorem{corollary}[theorem]{Corollary}
\numberwithin{equation}{section}
\newcommand{\N}{\mathsf N}
\newcommand{\E}{\mathcal E}
\newcommand{\Z}{\mathbb Z}
\newcommand{\rad}{\operatorname{rad}}
\title[The weak-regular zero-sum invariant of cyclic groups]{A Universal Formula for the Weak-Regular Zero-Sum Invariant of Cyclic Groups}
\author{Tony Newton\and Wenkai Yang}
\address{Newton Astro Labs, United Kingdom}
\email{tony.newton79@gmail.com}
\address{Center for Combinatorics\\
Nankai University\\
Tianjin 300071, P.R. China}
\email{9820250116@nankai.edu.cn}
\date{}
\begin{document}
\maketitle
\begin{abstract}
For a nontrivial finite abelian group $G$, $\N(G)$ is the least integer $\ell$ such that every sequence $S$ over $G$ with $|S|\ge\ell$ and multiplicities $\mathsf v_g(S)\le\operatorname{ord}(g)$ for all $g\in G$ has a nonempty zero-sum subsequence $T$ with $\mathsf v_g(T)=\mathsf v_g(S)>0$ for some $g$.
Gao et al.\ introduced $\N(G)$ in 2021 to study the universal zero-sum invariant.
Yang determined $\N(C_n)$ for $3\le n\le10^8$ and for four infinite families in the set $\E$ of orders where the known bounds differ, leaving the general case open.
For all $n\ge3$, we prove that $\N(C_n)$ equals $2n-\lceil2\sqrt{n+1}\rceil$ if $n=(6t-3)^2-3$ for some integer $t\ge1$, and is one larger otherwise.
We also show that infinitely many squares $c$ satisfy $d^2-c\in\E$ for infinitely many integers $d\ge c$, and obtain explicit bounds for the leading constant in Newton's asymptotic count of orders in $\E$.
\end{abstract}
\section{Introduction}
Let $G$ be a nontrivial finite abelian group in additive notation.
Sequences over $G$ are finite and unordered, and for $g\in G$ and each integer $m\ge0$, $g^m$ denotes the sequence consisting of $m$ repetitions of $g$.
For a sequence $S$, let $|S|$ denote its length, $\sigma(S)$ its sum in $G$, and $\mathsf v_g(S)$ the multiplicity of $g\in G$ in $S$.
The relation $T\mid S$ means that $T$ is a subsequence of $S$, so $g\mid S$ is equivalent to $\mathsf v_g(S)>0$.
A sequence $S$ is weak-regular if $\mathsf v_g(S)\le\operatorname{ord}(g)$ for every $g\in G$.
The invariant $\N(G)$ is the least integer $\ell$ such that every weak-regular sequence $S$ over $G$ with $|S|\ge\ell$ has a nonempty zero-sum subsequence $T\mid S$ satisfying $\mathsf v_g(T)=\mathsf v_g(S)$ for some $g\mid S$.
In 2021, Gao et al.~\cite{gao1} introduced $\N(G)$ to study the possible values of the universal zero-sum invariant as the prescribed family ranges over sets of weak-regular zero-sum sequences.

For the cyclic group $C_n$ of order $n\ge3$, the bounds of Gao et al.\ involve two minima.
For an integer $m\ge2$, let
\[
 A_m=\min_{a,b\ge1,\ ab\ge m}(a+b),\qquad
 B_m=\min_{\substack{a,b\ge1,\ ab\ge m\\\gcd(a,m-1)=1}}(a+b),
\]
where $a,b$ are integers.
Gao et al.~\cite[Lemma~3.3]{gao1} evaluated $A_m$, and Jiang and Yang~\cite[Lemma~4.2]{jy} determined the possible values of $B_m-A_m$.
For every integer $m\ge2$,
\begin{equation}\label{eq:arithmetic-bounds}
 A_m=\lceil2\sqrt m\rceil,\qquad A_m\le B_m\le A_m+1.
\end{equation}
For $n\ge3$, Gao et al.~\cite[Theorem~1.1(1)]{gao} showed that
\begin{equation}\label{bounds}
 2n-B_{n+1}+1\le\N(C_n)\le2n-A_{n+1}+1.
\end{equation}
The two bounds coincide whenever $B_{n+1}=A_{n+1}$.
We call $n\ge2$ exceptional if $B_{n+1}=A_{n+1}+1$ and denote the set of exceptional integers by $\E$.
For $n\in\E$ with $n\ge3$, we therefore have $\N(C_n)\in\{2n-A_{n+1},2n-A_{n+1}+1\}$.

Gao et al.~\cite[Proposition~5.2]{gao} proved that for every positive integer $t$,
\begin{equation}\label{eq:known-lower}
 n=(6t-3)^2-3\quad\Longrightarrow\quad n\in\E\ \text{ and }\ \N(C_n)=2n-A_{n+1}.
\end{equation}
For positive integers $d$, Jiang and Yang~\cite[Lemma~5.2]{jy} identified four further families of exceptional orders, namely $n=d(d-1)-26$ for $d\equiv1313$ or $1418\pmod{2730}$, and $n=d^2-64$ for $d\equiv\pm2192\pmod{30030}$.
Yang~\cite[Theorems~5.1 and~5.2]{yang} proved that $\N(C_n)=2n-A_{n+1}+1$ for all four families.
Using the classification of exceptional orders in~\cite[Lemma~5.1]{jy}, Yang~\cite[Corollary~5.3]{yang} proved that, for $3\le n\le10^8$, the lower value $2n-A_{n+1}$ occurs precisely when $n=(6t-3)^2-3$ for some positive integer $t$.
It remained to determine which bound in \eqref{bounds} is attained at an arbitrary exceptional order $n>10^8$.

\begin{theorem}\label{main}
For every integer $n\ge3$,
\[
 \N(C_n)=
 \begin{cases}
  2n-\lceil2\sqrt{n+1}\rceil,   &\text{if }n=(6t-3)^2-3\text{ for some positive integer }t,\\
  2n-\lceil2\sqrt{n+1}\rceil+1, &\text{otherwise}.
 \end{cases}
\]
\end{theorem}
For each exceptional $n$ other than the orders in \eqref{eq:known-lower}, Lemmas~\ref{cert} and~\ref{split} yield a weak-regular sequence $S$ of length $2n-A_{n+1}$ over two distinct generators of $C_n$.
Every nonempty zero-sum subsequence $T\mid S$ satisfies $\mathsf v_g(T)<\mathsf v_g(S)$ for every $g\mid S$.
Together with \eqref{bounds}, the inequality $\N(C_n)\ge |S|+1$ yields $\N(C_n)=2n-A_{n+1}+1$.

Determining which orders belong to $\E$ is a separate arithmetic problem.
Jiang and Yang~\cite[Section~5]{jy} conjectured that $\E$ contains families of orders beyond those described in their Lemma~5.2.
Newton~\cite[Theorem~5]{newton} constructed such a family with $n=d(d-1)-68$.
For the number $E(X)$ of exceptional orders up to $X$, Newton~\cite[Theorem~1]{newton} also proved that $E(X)=K\sqrt X+O_A(\sqrt X(\log X)^{-A})$ for every $A>0$ and some constant $K>0$ independent of $A$.

In Section~\ref{sec:families}, Corollary~\ref{cor:squares} shows that there are $\gg\sqrt Y/\log Y$ distinct squares $c\le Y$ for which $d^2-c\in\E$ for infinitely many integers $d\ge c$.
These squares yield pairwise disjoint families of exceptional orders.
The same section includes an arithmetic progression of integers $d$ found by Yang for which $n=d(d-1)-376$ is exceptional and $3\nmid n$.
Section~\ref{sec:asymp} contains the proof of Newton's counting formula and Yang's bounds $0.16746698455498<K<0.16746698455900$.

\section{The exact value of \texorpdfstring{$\N(C_n)$}{N(Cn)}}

We use Newton's description~\cite[Section~2, Lemma~2]{newton} of the pairs attaining $A_{n+1}$ to determine when $n\in\E$.
Every integer $n\ge2$ has a unique representation
\begin{equation}\label{canonical}
 n=d(d-k)-c,\qquad k\in\{0,1\},\quad 1\le c\le d-k,
 \quad d=\lceil\sqrt{n+1}\rceil.
\end{equation}
Indeed, $(d-1)^2<n+1\le d^2$, so $k=0$ when $d(d-1)<n+1\le d^2$ and $k=1$ when $(d-1)^2<n+1\le d(d-1)$.
In each interval $c=d(d-k)-n$ satisfies $1\le c\le d-k$.
Since $(d-\tfrac12)^2=d(d-1)+\tfrac14$ and $n+1$ is an integer, \eqref{eq:arithmetic-bounds} yields $A_{n+1}=\lceil2\sqrt{n+1}\rceil=2d-k$.
For $k\in\{0,1\}$ and every positive integer $c$, let
\[
 J_{k,c}=\{h\in\Z:h(h+k)<c\},\qquad D_h=c-h(h+k).
\]
Every pair of integers with sum $2d-k$ has the form $(d+h,d-k-h)$ for some $h\in\Z$.
Since $(d+h)(d-k-h)=n+D_h$, the product is at least $n+1$ exactly when $h\in J_{k,c}$.
For these $h$ both entries of the pair are positive, since their sum and product are positive.
Moreover, $\gcd(d+h,n)=\gcd(d+h,D_h)$.
Thus $B_{n+1}=A_{n+1}$ if and only if $\gcd(d+h,D_h)=1$ for some $h\in J_{k,c}$.
Since $B_{n+1}\le A_{n+1}+1$ by \eqref{eq:arithmetic-bounds}, we have
\begin{equation}\label{gcd}
 n\in\E\quad\Longleftrightarrow\quad
 \gcd(d+h,D_h)>1\quad\text{for every }h\in J_{k,c}.
\end{equation}

For $n=d^2-64$ with $d\ge64$ and $d\equiv\pm2192\pmod{30030}$, Yang~\cite[proof of Theorem~5.2]{yang} used $a=d+7$, $b=d-7$ and $ab-n=uv=15$, where $\{u,v\}=\{3,5\}$.
By B\'ezout's identity, Yang obtained a unit $x$ modulo $n$ satisfying $ux\equiv-a$ and $bx\equiv-v\pmod n$.
For $C_n=\langle e\rangle$, these congruences imply that every zero-sum subsequence $T\mid e^{n-a}\cdot(xe)^{n-b}$ satisfies $\mathsf v_e(T)<n-a$ and $\mathsf v_{xe}(T)<n-b$.
Lemma~\ref{cert} extends this construction to other factorisations of $ab-n$.
\begin{lemma}\label{cert}
Let $n\ge3$ be an integer, and let $a,b,i,j$ be positive integers satisfying
\[
 a+b=A_{n+1},\quad ab-ij=n,\quad i<a<n,\quad j<b<n,
 \quad b+i<n,\quad \gcd(a,i)=\gcd(b,j)=1.
\]
Then $\N(C_n)=2n-A_{n+1}+1$.
\end{lemma}
\begin{proof}
For $C_n=\langle g\rangle$, we first construct a generator $zg\ne g$ with $bz\equiv-i$ and $jz\equiv-a\pmod n$.
Since $\gcd(b,j)=1$, there exist integers $u,v$ with $ub+vj=1$.
Let $z$ be the least nonnegative residue of $-ui-va$ modulo $n$.
Since $ab-ij=n$,
\begin{equation}\label{eq:generator}
 bz\equiv-i(ub+vj)=-i,\qquad jz\equiv-a(ub+vj)=-a\pmod n.
\end{equation}
By \eqref{eq:generator}, $\gcd(z,n)$ divides $\gcd(a,i)=1$.
Also $z\ne1$, since $bz\equiv-i\pmod n$ and $0<b+i<n$.
Hence $g$ and $zg$ are distinct generators of $C_n$.

We now prove $\N(C_n)\ge2n-A_{n+1}+1$ using the sequence $S=g^{n-a}\cdot(zg)^{n-b}$.
Both $g$ and $zg$ have order $n$, so $S$ is weak-regular and $|S|=2n-a-b=2n-A_{n+1}$.
For every nonempty zero-sum subsequence $T=g^x\cdot(zg)^y\mid S$, we have $0\le x\le n-a$ and $0\le y\le n-b$.
Since $\sigma(T)=(x+yz)g=0$ and $\operatorname{ord}(g)=n$, we have $x+yz\equiv0\pmod n$.
If $x=n-a$, then $yz\equiv a\equiv-jz\pmod n$, so $\gcd(z,n)=1$ implies $y\equiv-j\pmod n$ and hence $y\ge n-j>n-b$.
If $y=n-b$, then $x\equiv bz\equiv-i\pmod n$, so $x\ge n-i>n-a$.
Thus $\mathsf v_g(T)<\mathsf v_g(S)$ and $\mathsf v_{zg}(T)<\mathsf v_{zg}(S)$ for every nonempty zero-sum subsequence $T\mid S$.
By the definition of $\N(C_n)$, we have $\N(C_n)\ge|S|+1=2n-A_{n+1}+1$, and \eqref{bounds} yields equality.
\end{proof}

\begin{lemma}\label{split}
Let $a,b$ be positive integers and $n\ge2$ an integer.
Suppose that $D=ab-n>0$ and $\gcd(a,b,D)=1$.
There exist positive integers $i,j$ such that $D=ij$ and $\gcd(a,i)=\gcd(b,j)=1$.
If in addition $n\in\E$ and $a+b=A_{n+1}$, then every such factorisation satisfies $1<i,j<D$.
\end{lemma}
\begin{proof}
For the factorisation $D=ij$, let $j$ be the product of the prime powers $p^e\parallel D$ for which $p\mid a$, with the empty product equal to $1$, and let $i=D/j$.
Then $\gcd(a,i)=1$, and $\gcd(b,j)=1$ since $\gcd(a,b,D)=1$.

We show that $1<i,j<D$ when $n\in\E$ and $a+b=A_{n+1}$.
Since $ab=n+D\ge n+1$, both $(a,b)$ and $(b,a)$ attain the minimum for $A_{n+1}$, whereas $B_{n+1}>A_{n+1}$.
Hence $\gcd(a,D)=\gcd(a,n)>1$ and $\gcd(b,D)=\gcd(b,n)>1$.
In any factorisation $D=ij$ with $\gcd(a,i)=\gcd(b,j)=1$, every prime divisor of $\gcd(a,D)$ divides $j$ and every prime divisor of $\gcd(b,D)$ divides $i$.
Thus $i,j>1$, and $ij=D$ implies $i,j<D$.
\end{proof}

\begin{proof}[Proof of Theorem~\ref{main}]
If $n\notin\E$, then \eqref{eq:arithmetic-bounds} implies $B_{n+1}=A_{n+1}$, so $\N(C_n)=2n-A_{n+1}+1$ by \eqref{bounds}.
Suppose $n\in\E$ and let $d,k,c$ be as in \eqref{canonical}.
For $(k,c)\ne(0,3)$ we will find a pair with sum $A_{n+1}$ satisfying the hypotheses of Lemma~\ref{cert}.

If $k=1$, the pair $(a,b)=(d,d-1)$ satisfies $a+b=A_{n+1}$, $ab-n=c$ and $\gcd(a,b)=1$.
Since $D_0=D_{-1}=c$, condition \eqref{gcd} requires both $\gcd(d,c)>1$ and $\gcd(d-1,c)>1$.
Consequently $c\ge3$, since one of $d,d-1$ is odd, and $d\ge c+1\ge4$.
By Lemma~\ref{split}, there exist positive integers $i,j$ such that $ij=c$, $\gcd(a,i)=\gcd(b,j)=1$ and $1<i,j<c\le d-1$.
Since $c\le d-1$, we have $n=d(d-1)-c\ge(d-1)^2$, so $a,b<n$ and $b+i<2d-2<(d-1)^2\le n$.
Thus Lemma~\ref{cert} yields $\N(C_n)=2n-A_{n+1}+1$.

For $k=0$ and $c\le4$, the only possibility for $n\in\E$ is $c=3$.
Indeed, $c=1$ has $D_0=1$, and $c=2$ has $D_1=1$, contrary to \eqref{gcd}.
If $c=4$, then $D_{-1}=D_1=3$, so \eqref{gcd} requires $3\mid d-1$ and $3\mid d+1$, whence $3\mid2$, a contradiction.
For $c=3$, we have $J_{0,3}=\{-1,0,1\}$, $D_0=3$ and $D_{-1}=D_1=2$.
Thus $n\in\E$ exactly when $3\mid d$ and $d$ is odd, that is, $d\equiv3\pmod6$.
In this case $n=(6t-3)^2-3$ for a positive integer $t$, and $\N(C_n)=2n-A_{n+1}$ by \eqref{eq:known-lower}.

It remains to find $a,b$ with $a+b=2d$, $D=ab-n>0$ and $\gcd(a,b,D)=1$ when $k=0$ and $c\ge5$.
If at least one of $d,c$ is even, let $(a,b)=(d-1,d+1)$, so $D=c-1$.
Every common prime divisor of $a,b$ divides $b-a=2$.
If $d$ is even then $a,b$ are odd, and if $d$ is odd then $c$ is even and $D$ is odd.
Thus $\gcd(a,b,D)=1$.
If $d,c$ are both odd, let $(a,b)=(d-2,d+2)$, so $D=c-4>0$.
Since $a,b$ are odd and $b-a=4$, we have $\gcd(a,b)=1$.

For each of these two pairs, $a+b=2d=A_{n+1}$, so Lemma~\ref{split} yields $D=ij$ with $\gcd(a,i)=\gcd(b,j)=1$ and $1<i,j<D$.
When $a=d-1$, we have $D=c-1\le a$, and when $a=d-2$, we have $D=c-4<a$.
Thus $i<a$ and $j<b$ in both cases.
Since $d\ge c\ge5$, we have $a,b\le d+2$ and $b+i<2d+2<d(d-1)\le n$.
Lemma~\ref{cert} now yields $\N(C_n)=2n-A_{n+1}+1$.
\end{proof}

\section{Exceptional offsets and quadratic families}\label{sec:families}

For a positive integer $m$, let $\rad(m)$ denote the product of its distinct prime divisors, with $\rad(1)=1$.
For $k\in\{0,1\}$ and each positive integer $c$, let
\begin{align*}
 M_{k,c}&=\rad\!\left(\prod_{h\in J_{k,c}}D_h\right),\\
 R_{k,c}&=\{d\bmod M_{k,c}:\gcd(d+h,D_h)>1\text{ for every }h\in J_{k,c}\}.
\end{align*}
For each $h\in J_{k,c}$, the condition $\gcd(d+h,D_h)>1$ depends only on $d\bmod\rad(D_h)$.
For $d\ge\max\{3,c+k\}$, the integer $n=d(d-k)-c$ satisfies \eqref{canonical}, and by \eqref{gcd} we have $n\in\E$ exactly when $d\bmod M_{k,c}\in R_{k,c}$.
Thus the set of positive integers $d$ for which \eqref{canonical} defines an exceptional order with offset $(k,c)$ has natural density $\rho_{k,c}=|R_{k,c}|/M_{k,c}$.
We call $(k,c)$ admissible if $R_{k,c}\ne\varnothing$.

\begin{theorem}\label{square}
Let $p<r$ be odd primes with $p\mid r-1$ and $p^2>p+r$.
Let $s=p+r$, $A=s/2$, $c=A^2$ and $M=\prod_{\ell<s,\ \ell\text{ prime}}\ell$.
By the Chinese remainder theorem there is a unique integer $0\le d_0<M$ satisfying $d_0\equiv-A\pmod\ell$ for $\ell\in\{p,r\}$ and $d_0\equiv A\pmod\ell$ for every other prime $\ell<s$.
For every $d\equiv d_0\pmod M$ with $d\ge c$, the integer $n=d^2-c$ is exceptional.
In particular $\rho_{0,c}\ge1/M$.
\end{theorem}
\begin{proof}
For $d\ge c$ with $d\equiv d_0\pmod M$, we prove that $\gcd(d+h,D_h)>1$ for every $h\in J_{0,c}$.
Let $h\in J_{0,c}$ and $x=A+h$, so $1\le x<s$ and $D_h=x(s-x)$.
The congruences defining $d_0$ imply $d+h\equiv x-s\pmod\ell$ for $\ell\in\{p,r\}$.
If $x\in\{1,r\}$, then $p\mid s-x$ since $p\mid r-1$, $s-1=p+(r-1)$ and $s-r=p$.
Hence $p$ divides both $d+h$ and $D_h$.
If $x=p$, then $s-x=r$, so $r$ divides both $d+h$ and $D_h$.
If $x\notin\{1,p,r\}$, then $x$ has a prime divisor $\ell\notin\{p,r\}$, since every product of at least two primes from $\{p,r\}$ is at least $p^2>s>x$.
Then $\ell<s$ and $d+h\equiv A+h=x\equiv0\pmod\ell$, so $\ell$ divides both $d+h$ and $D_h$.
Consequently \eqref{gcd} yields $n\in\E$.
Moreover, $x$ ranges over $1,\ldots,s-1$, so the prime divisors of $\prod_{h\in J_{0,c}}D_h$ are precisely the primes less than $s$.
It follows that $M_{0,c}=M$ and $d_0\bmod M\in R_{0,c}$, whence $\rho_{0,c}\ge1/M$.
\end{proof}

Fouvry~\cite[Theorem~1]{fouvry} proved the following estimate for prime divisors of $r-1$, with the corrected exponent $0.6683>2/3$ in Fouvry and Tenenbaum~\cite[Section~3, paragraph after Lemma~3.5]{ft}.
\begin{lemma}\label{lem:shifted-primes}
For all sufficiently large $X$, the number of primes $r\le X$ such that $r-1$ has a prime divisor greater than $r^{2/3}$ is $\gg X/\log X$.
\end{lemma}

\begin{corollary}\label{cor:squares}
The number $Q(Y)$ of positive square offsets $c\le Y$ with $\rho_{0,c}>0$ satisfies $Q(Y)\gg\sqrt Y/\log Y$ for sufficiently large $Y$.
Distinct square offsets with $\rho_{0,c}>0$ yield disjoint infinite families of exceptional orders $n=d^2-c$, each satisfying $\N(C_n)=2n-2d+1$ for the canonical parameter $d$.
\end{corollary}
\begin{proof}
For $X=\sqrt Y$ sufficiently large, Lemma~\ref{lem:shifted-primes} yields $\gg X/\log X$ primes $8<r\le X$ for which the largest prime divisor $p$ of $r-1$ exceeds $r^{2/3}$.
For each such $r$, let $s=p+r$ and $c=(s/2)^2$.
The primes $p<r$ are odd and $p^2>r^{4/3}>2r>s$, so Theorem~\ref{square} yields $\rho_{0,c}>0$.
Since $p\mid r-1$, we have $p\mid s-1$ and $p>\sqrt s$ by $p^2>s$.
Two distinct primes greater than $\sqrt{s}$ cannot both divide $s-1$, so $s$ determines both $p$ and $r=s-p$.
Thus distinct such primes $r$ yield distinct squares $c=(s/2)^2<r^2\le Y$, whence $Q(Y)\gg\sqrt Y/\log Y$.

For each square $c$ with $\rho_{0,c}>0$, at least one class in $R_{0,c}$ contains infinitely many integers $d\ge\max\{3,c\}$.
By \eqref{gcd} each such $d$ yields an exceptional order $n=d^2-c$.
The uniqueness in \eqref{canonical} precludes the same order $n$ arising from two distinct offsets.
Since no square equals $3$, Theorem~\ref{main} yields $\N(C_n)=2n-2d+1$ for every such order.
\end{proof}

For $(p,r)=(5,11)$, Theorem~\ref{square} yields $c=64$ and $d\equiv2192\pmod{30030}$.
Since $J_{0,64}=-J_{0,64}$ and $D_{-h}=D_h$, the criterion \eqref{gcd} also holds for $d\equiv-2192\equiv27838\pmod{30030}$.
Further examples of $(p,r,c)$ are $(11,23,289)$, $(7,29,324)$, $(13,53,1089)$ and $(17,103,3600)$.
For each prime pair satisfying the hypotheses of Theorem~\ref{square} with $r\le2000$, we used the least $d\ge c$ with $d\equiv d_0\pmod M$ and checked $\gcd(d+h,D_h)>1$ for every $h\in J_{0,c}$.
There are 163 such pairs and 185787 triples $(p,r,h)$ in this calculation.

Table~\ref{tab:families} lists all the admissible residue classes of $d$ for the six offsets of positive density with $c\le150$, in order of the least exceptional $n$.
Newton~\cite[Section~6, Table~1]{newton} determined their densities.
For each offset in the table we enumerated $0\le d<M_{k,c}$, retaining $d$ precisely when for every $h\in J_{k,c}$ there exists a prime $p\mid D_h$ with $d\equiv-h\pmod p$.
In five rows the indicated period is $P=M_{k,c}$.
For $(1,68)$ the 22 residues modulo $M_{1,68}=60138078$ are the eleven lifts of each of $1332104$ and $4134995$ modulo $P=5467098$.

\begin{table}[htbp]
\centering\small
\caption{Exceptional orders and admissible residue classes for six offsets.}\label{tab:families}
\begin{tabular}{|r|r|r|r|l|l|}\hline
$k$&$c$&least $n$&$P$&$d\bmod P$&$\rho_{k,c}$\\\hline
0&3&6&6&3&$1/6$\\\hline
1&26&1,722,630&2730&1313, 1418&$1/1365$\\\hline
0&64&4,804,800&30030&2192, 27838&$1/15015$\\\hline
1&86&336,031,800,720&3675210&579683, 3095528&$1/1837605$\\\hline
1&68&1,774,499,734,644&5467098&1332104, 4134995&$1/2733549$\\\hline
0&121&12,398,997,330,720&9699690&3521221, 6178469&$1/4849845$\\\hline
\end{tabular}
\end{table}

There is exactly one exceptional order $2\le n\le10^{12}$ in addition to the five families listed by Jiang and Yang~\cite[Lemma~5.2]{jy}.
Indeed, the product of the twelve primes up to $37$ exceeds $10^{12}$, so $n$ has at most eleven distinct prime divisors.
There is a set of eleven primes containing all prime divisors of $n$.
By Lemma~\ref{lem:jacobsthal-max}, every interval of 58 consecutive integers contains an integer coprime to the product of these eleven primes and hence to $n$.
If $c\ge842$, then $\{-29,\ldots,28\}\subseteq J_{k,c}$ for both $k=0$ and $k=1$, since $h(h+k)\le841$ throughout this interval.
For some $-29\le h\le28$ we therefore have $\gcd(d+h,D_h)=\gcd(d+h,n)=1$, so $n\notin\E$ by \eqref{gcd}.
For each $k\in\{0,1\}$ and $1\le c\le841$, testing \eqref{gcd} over all integers $d\ge\max\{2,c+k\}$ with $2\le d(d-k)-c\le10^{12}$ yields 166667 orders for $(0,3)$, 732 for $(1,26)$, 67 for $(0,64)$ and one for $(1,86)$.
No other offset occurs, and the order for $(1,86)$ is $336031800720$.

For every exceptional $n$ with $(k,c)\in\{(1,68),(1,86)\}$, Theorem~\ref{main} yields $\N(C_n)=2n-2d+2$.
For $(k,c)=(0,121)$, every exceptional $n$ satisfies $\N(C_n)=2n-2d+1$.

For the offset $(1,376)$, the following progression consists entirely of exceptional orders $n$ with $3\nmid n$.
Let $d_0=40997556012132627723$, $P=191896343851534412090$ and $d=d_0+Pt$ for integers $t\ge0$.
For odd $h\in J_{1,376}=\{-19,\ldots,18\}$, the prime $2$ divides $d_0+h$, $D_h$ and $P$.
For $-9\le j\le9$, let
\[
 (p_j)_{j=-9}^{9}=(5,17,97,61,13,5,173,7,11,47,5,89,167,19,7,5,83,13,17).
\]
For every even $h=2j\in J_{1,376}$, the prime $p_j$ divides $d_0+2j$, $D_{2j}$ and $P$.
Thus $\gcd(d_0+h,D_h,P)>1$ for every $h\in J_{1,376}$.
Since $d+h\equiv d_0+h\pmod P$, we have $\gcd(d+h,D_h)\ge\gcd(d_0+h,D_h,P)>1$, so $n=d(d-1)-376\in\E$ by \eqref{gcd}.
We also have $3\nmid n$, since $d(d-1)\equiv0$ or $2\pmod 3$ and $376\equiv1\pmod 3$.
Theorem~\ref{main} yields $\N(C_n)=2n-2d+2$ for every integer $t\ge0$.

For $3\le n\le10^6$ we also enumerated the pairs of positive integers $a,b$ with $a+b=A_{n+1}$ and $ab\ge n+1$, and tested whether any such pair satisfies $\gcd(a,n)=1$.
Exactly 167 orders in this range are exceptional, all of the form $(6t-3)^2-3$ with $t$ a positive integer.
For the least order in each row of Table~\ref{tab:families} other than $(0,3)$, and for $d=d_0$ at $(1,376)$, we verified the hypotheses of Lemma~\ref{cert} and checked $\gcd(z,n)=1$, $bz\equiv-i\pmod n$ and $jz\equiv-a\pmod n$.
In particular, at the least orders for $(1,86)$, $(1,68)$ and $(0,121)$ we obtain
\begin{align*}
 \N(C_{336031800720})&=672062442076,\\
 \N(C_{1774499734644})&=3548996805082,\\
 \N(C_{12398997330720})&=24797987618999.
\end{align*}
For each $k\in\{0,1\}$ and $1\le c\le20000$, we tested whether $R_{k,c}\ne\varnothing$.
For each $h\in J_{k,c}$, the condition $\gcd(d+h,D_h)>1$ requires $d\equiv-h\pmod p$ for some prime $p\mid D_h$.
If the congruences of a branch do not yet ensure this condition for $h$, the search considers each prime $p\mid D_h$ for which no residue modulo $p$ has been specified.
The congruence $d\equiv-h\pmod p$ then satisfies the condition at every $h'\in J_{k,c}$ with $p\mid D_{h'}$ and $h'\equiv h\pmod p$.
By the Chinese remainder theorem, $R_{k,c}\ne\varnothing$ exactly when some branch satisfies the condition at every $h\in J_{k,c}$.
Newton~\cite[Section~6]{newton} reported progressions for 89 distinct pairs with $c\le3000$.
Our enumeration yields exactly 89 admissible pairs with $c\le3000$ and 292 further pairs with $3000<c\le20000$.
Of the 381 admissible pairs through $c=20000$, 56 have $k=0$ and 325 have $k=1$.
For each of the 380 pairs other than $(0,3)$, we verified $ab-n=ij$ and the two congruences $bz\equiv-i\pmod n$ and $jz\equiv-a\pmod n$ for one admissible $d$.

\section{Counting exceptional orders}\label{sec:asymp}

For an integer $m>1$, let $g(m)$ be the least integer $\ell$ such that every interval of $\ell$ consecutive integers contains an integer coprime to $m$, and let $\omega(m)$ be the number of distinct prime divisors of $m$.
The following bounds on $g(m)$ are due to Vaughan~\cite[Theorem, p.~329]{vaughan} and Kanold~\cite[Satz~4]{kanold}.
\begin{lemma}\label{lem:jacobsthal-bounds}
For every integer $m>1$, we have $g(m)\ll\omega(m)^2(\log(2\omega(m)))^4$ and $g(m)\le2^{\omega(m)}$.
\end{lemma}

Newton~\cite[Theorem~1]{newton} obtained the following asymptotic formula for the number of exceptional orders.
\begin{theorem}\label{asymp}
Let $E(X)=\#(\E\cap[2,X])$.
The series $K=\sum_{k=0}^1\sum_{c\ge1}\rho_{k,c}$ converges and $K\ge1/6$.
For every $A>0$, as $X\to\infty$,
\[
 E(X)=K\sqrt X+O_A\bigl(\sqrt X(\log X)^{-A}\bigr).
\]
\end{theorem}
\begin{proof}
For each $d$ with $d\bmod M_{k,c}\in R_{k,c}$, we first show that $d(d-k)-c$ has a divisor $q$ with $\omega(q)\gg c^{1/6}$ and with every prime divisor at most $c$.
For $k\in\{0,1\}$, $c\ge1$ and $D\ge1$, let $H_{k,c}(D)$ count the integers $1\le d\le D$ with $d\bmod M_{k,c}\in R_{k,c}$.
Let $F(d)=d(d-k)-c$ for every integer $d$, and let $q=\gcd(|F(d)|,M_{k,c})$ when $d$ is counted by $H_{k,c}(D)$.
For each $h\in J_{k,c}$ there is a prime $p$ dividing $d+h$ and $D_h$.
Since $(d+h)(d-k-h)=F(d)+D_h$ and $p\mid M_{k,c}$, we have $p\mid q$.
Thus $q>1$, and no integer in $d+J_{k,c}$ is coprime to $q$.
The inequality $|h+k/2|<\sqrt{c+k^2/4}$ defining $J_{k,c}$ shows that $J_{k,c}$ consists of $\asymp\sqrt c$ consecutive integers, uniformly for $k\in\{0,1\}$.
By the definition of $g(q)$ and Lemma~\ref{lem:jacobsthal-bounds}, $|J_{k,c}|<g(q)\ll\omega(q)^2(\log(2\omega(q)))^4\ll\omega(q)^3$.
Thus $\omega(q)\gg c^{1/6}$.
Every prime dividing $q$ divides some $D_h\le c$.

We next bound $H_{k,c}(D)$ uniformly in $k$, $c$ and $D$.
For each integer $d$ let $W(d)=\#\{p\le c:p\text{ prime},\ p\mid F(d)\}$.
If $d$ is counted by $H_{k,c}(D)$, then $W(d)\ge\omega(q)$.
For every positive integer $r$, $\binom{W(d)}r\gg_r c^{r/6}$ on these integers $d$ once $c$ is sufficiently large in terms of $r$.
For any set $\mathcal P$ of $r$ distinct primes at most $c$, the polynomial $F$ has at most two roots modulo each $p\in\mathcal P$, hence at most $2^r$ roots modulo $\prod_{p\in\mathcal P}p$ by the Chinese remainder theorem.
Summing over all such sets $\mathcal P$, we obtain
\[
 \sum_{1\le d\le D}\binom{W(d)}r
 \le 2^r\sum_{|\mathcal P|=r}\left(\frac{D}{\prod_{p\in\mathcal P}p}+1\right)
 \ll_r D(1+\log c)^r+c^r,
\]
where $\sum_{p\le c}1/p\le1+\log c$ and the number of sets $\mathcal P$ is at most $c^r$.
It follows that
\begin{equation}\label{eq:uniform-count}
 H_{k,c}(D)\ll_r D c^{-r/6}(1+\log c)^r+c^{5r/6},
\end{equation}
also for bounded $c$, since $H_{k,c}(D)\le D$.

Periodicity yields the bound for the tail of the series defining $K$.
For each $k,c$, we have $H_{k,c}(D)/D\to\rho_{k,c}$ as $D\to\infty$, so \eqref{eq:uniform-count} implies $\rho_{k,c}\ll_r c^{-r/6}(1+\log c)^r$.
For every $B>0$, summing this estimate with $r>6(B+2)$ and using $(1+\log c)^r\ll_r c$, we obtain
\begin{equation}\label{eq:density-tail}
 \sum_{k=0}^1\sum_{c>Y}\rho_{k,c}\ll_B Y^{-B}\qquad(Y\ge2).
\end{equation}
Thus the series defining $K$ converges, and $\rho_{0,3}=1/6$ implies $K\ge1/6$.

We count the orders $n\le X$ with $c\le Y=\lfloor\log X\rfloor$ by residue classes modulo $M_{k,c}$.
For each such $k,c$, \eqref{canonical} requires $\max\{2,c+k\}\le d\le k/2+\sqrt{X+c+k^2/4}$, with $d=2$ excluded when $(k,c)=(1,1)$ since then $n=1$.
This interval contains $\sqrt X+O(c+1)$ integers for sufficiently large $X$.
Each complete period contributes $|R_{k,c}|$ exceptional orders, so the count for $k,c$ is $\rho_{k,c}\sqrt X+O(c+M_{k,c})$.
Since $M_{k,c}\le c^{|J_{k,c}|}$ and $|J_{k,c}|\ll\sqrt c$, the sum of these errors over $c\le Y$ and $k\in\{0,1\}$ is at most $\exp(O(\sqrt Y\log(2Y)))=X^{o(1)}$.

For exceptional orders $n\le X$ with $c>Y$, we have $F(d)=n$, $q\mid n$ and $\omega(q)\le\log X/\log2$, so $\omega(q)\gg c^{1/6}$ implies $c\le b(\log X)^6$ for some absolute constant $b>0$.
Also $d=\lceil\sqrt{n+1}\rceil\le2\sqrt X$ for sufficiently large $X$.
Let $r=\lfloor6(A+2)\rfloor+1$.
By \eqref{eq:uniform-count} with $D=2\sqrt X$, the total number of these orders is
\[
 \ll_r \sqrt X\sum_{c>Y}c^{1-r/6}+\sum_{1\le c\le b(\log X)^6}c^{5r/6}
 \ll_r \sqrt X\,Y^{2-r/6}+(\log X)^{5r+6}.
\]
By \eqref{eq:density-tail} with $B=A$, the difference between $K\sqrt X$ and the main term for $c\le Y$ is $O_A(\sqrt X\,Y^{-A})$.
Since $Y=\lfloor\log X\rfloor$ and $r/6>A+2$, the total error is $O_A(\sqrt X(\log X)^{-A})$.
The uniqueness in \eqref{canonical} ensures that each exceptional order is counted once, proving the asymptotic formula for $E(X)$.
\end{proof}

Theorem~\ref{main} also determines how many exceptional orders attain each endpoint in \eqref{bounds}.
For $X\ge3$, the number of orders $n=(6t-3)^2-3\le X$ with $t$ a positive integer is $\lfloor(\sqrt{X+3}+3)/6\rfloor=\sqrt X/6+O(1)$.
Since $A_3=B_3=4$ by the pair $(1,3)$, every exceptional order is at least $3$.
Subtracting the number of orders $(6t-3)^2-3$ from $E(X)$ in Theorem~\ref{asymp}, we obtain $(K-1/6)\sqrt X+O_A(\sqrt X(\log X)^{-A})$ exceptional orders $n\le X$ with $\N(C_n)=2n-A_{n+1}+1$.

\subsection*{Numerical bounds for the leading constant}
For $Y\ge1$, let $K_Y=\sum_{k=0}^1\sum_{1\le c\le Y}\rho_{k,c}$.
We prove that
\[
  0.16746698455498<K<0.16746698455900.
\]
By Newton~\cite[Section~6, Table~1]{newton}, the six densities in Table~\ref{tab:families} are the only nonzero densities for $c\le150$, and their sum is $K_{150}=80115938797/478398410490$.
Counting admissible residues for $1\le c\le20000$, we obtain
\begin{align*}
 0.1674669845549810415683&<K_{3000}<0.1674669845549810415684,\\
 0&<K_{20000}-K_{3000}<6.56\times10^{-37}.
\end{align*}
Of the 89 admissible pairs with $c\le3000$, 23 have $k=0$ and 66 have $k=1$.

The finite calculation counts each class in $R_{k,c}$ exactly once.
For an $h\in J_{k,c}$ whose condition is still unsatisfied, list in increasing order the primes $p\mid D_h$ for which the residue of $d$ is unspecified and $-h\bmod p$ is permitted.
In the branch corresponding to $p$, impose $d\equiv-h\pmod p$ and $d\not\equiv-h\pmod{p'}$ at every earlier prime $p'$ in the list.
These branches partition the admissible residues according to the least prime in the list satisfying the congruence at $h$.
An empty list contributes zero.
Once all $h$ are covered, the Chinese remainder theorem counts the completions by the product of the numbers of permitted residues at the unspecified primes dividing $M_{k,c}$.
The total number of completions divided by $M_{k,c}$ equals $\rho_{k,c}$.

We next bound $\rho_{k,c}$ for $c>20000$.
For $F(d)=d(d-k)-c$, let $W(d)$ count the primes $p\le c$ dividing $F(d)$, and let $q=\gcd(|F(d)|,M_{k,c})$.
For $d$ uniformly distributed modulo $\prod_{p\le c}p$ and any real $z>1$, the Chinese remainder theorem yields
\[
 \mathbb E[z^{W(d)}]=\prod_{p\le c}\left(1+\frac{(z-1)r_p}p\right),
 \qquad r_p=\#\{a\bmod p:F(a)\equiv0\pmod p\}\le2.
\]
Since $M_{k,c}\mid\prod_{p\le c}p$, Markov's inequality yields $\rho_{k,c}\le z^{-w}\mathbb E[z^{W(d)}]$ whenever $W(d)\ge w$ for every $d$ with $d\bmod M_{k,c}\in R_{k,c}$.
The open interval $|h+k/2|<\sqrt{c+k^2/4}$ contains $L=|J_{k,c}|\ge2\sqrt{c+k^2/4}-1\ge2\sqrt c-1$ integers.
For each admissible $d$, none of the $L$ consecutive integers in $d+J_{k,c}$ is coprime to $q$, so $L<g(q)$ and $\omega(q)\le W(d)$.

For $i\ge1$, let $H(i)=\max_{\omega(m)=i}g(m)$.
The following values of $H(i)$ are from Ziller~\cite[Tables~1 and~2]{ziller}.
\begin{lemma}\label{lem:jacobsthal-max}
We have $H(11)=58$ and
\[
 \begin{aligned}
  (H(i))_{i=26}^{34}&=(264,284,300,312,332,354,378,390,420),\\
  (H(i))_{i=35}^{43}&=(438,462,482,500,520,544,566,588,610).
 \end{aligned}
\]
\end{lemma}

For $20000<c\le10^5$, Lemma~\ref{lem:jacobsthal-max} yields a lower bound on $W(d)$ for every admissible $d$.
The function $H(i)$ is nondecreasing, since adjoining a prime factor cannot decrease $g(m)$.
If $(H(i)+1)^2<4c$, then $H(i)<2\sqrt c-1\le L<g(q)$, so $\omega(q)>i$.
In particular, $(H(26)+1)^2=265^2<4c$, and hence $W(d)\ge\omega(q)\ge w(c)$, where
\[
 w(c)=27+\#\{27\le i\le43:(H(i)+1)^2<4c\}.
\]
Let $[a,b]$ run through the maximal integer intervals in $20000<c\le10^5$ on which $w(c)$ is constant.
With $z=10$ and $r_p\le2$, summation over both $k$ yields
\[
 K_{10^5}-K_{20000}\le
 \sum_{[a,b]}\frac{2(b-a+1)}{10^{w(b)}}\prod_{p\le b}\left(1+\frac{18}{p}\right)
 <3.920621154609054\times10^{-12}.
\]
There are 18 intervals $[a,b]$.
Starting with $u=10^{16}$ and replacing $u$ by $\lceil u(p+18)/p\rceil$ for successive primes $p\le b$, we obtain $10^{-16}u\ge\prod_{p\le b}(1+18/p)$ at each endpoint $b$.
Substitution of these rational upper bounds yields the stated inequality.

Rosser and Schoenfeld~\cite[Theorem~5, (3.18)]{rosser} proved that $\sum_{p\le x}1/p<\log\log x+B+1/(2\log^2 x)$ for $x\ge286$, where $B<0.262$.
Since $0.262+1/(2\log^2(10^5))<0.30$, we have the following bound.
\begin{lemma}\label{lem:prime-reciprocals}
For every real $x\ge10^5$, we have $\sum_{p\le x}1/p<\log\log x+0.30$, where the sum is over primes.
\end{lemma}

Suppose that $W(d)\ge w$ on the admissible residues for both $k$ throughout an interval of offsets in $(10^5,U]$.
Using $z=10$, retaining the factors for $p\mid210$ and using $1+18/p\le e^{18/p}$ for the other primes, we obtain from Lemma~\ref{lem:prime-reciprocals} that the contribution of this interval to $K$ is at most
\[
 D(U,w)=\frac{2U}{10^w}\prod_{p\mid210}\left(1+\frac{18}{p}\right)
 \exp\!\left(18\left(\log\log U+0.30-\sum_{p\mid210}\frac1p\right)\right).
\]
Since $L\ge2\sqrt c-1>610=H(43)$ for $c>10^5$, Lemma~\ref{lem:jacobsthal-max} implies $W(d)\ge44$ on the admissible residues.
Thus $K_{10^9}-K_{10^5}\le D(10^9,44)<1.7\times10^{-15}$.

We next bound $W(d)$ for $c>10^9$ by counting integers in $d+J_{k,c}$ coprime to $q$.
For a squarefree positive integer $P$, let $\delta=\varphi(P)/P$.
By inclusion--exclusion, the number of integers coprime to $P$ in a half-open interval of length $t$ differs from $\delta t$ by at most $2^{\omega(P)}$, since the error in counting multiples of each divisor of $P$ is at most one.
For a prime $p\nmid P$, division by $p$ identifies the multiples of $p$ coprime to $P$ in that interval with the integers coprime to $P$ in an interval of length $t/p$.
For every integer $s\ge\omega(q)$, the sum $\sum_{p\mid q,\,p\nmid P}1/p$ is at most the sum of the reciprocals of the $s$ smallest primes not dividing $P$.
Among the $L$ integers in $d+J_{k,c}$ we first count those coprime to $P$ and then subtract an upper bound for the multiples of each $p\mid q$ with $p\nmid P$.
Thus the number coprime to $q$ is at least
\[
 \delta L\left(1-\sum_{\substack{p\mid q\\p\nmid P}}\frac1p\right)-(s+1)2^{\omega(P)}.
\]
For $c>10^9$, let $P=210$ and $s=60$.
The reciprocals of the first $60$ primes greater than $7$ sum to less than $0.85$.
Since $(48/210)(2\sqrt{10^9}-1)(1-0.85)>61\cdot2^4$, the inequality $\omega(q)\le60$ would imply that $d+J_{k,c}$ contains an integer coprime to $q$.
Hence $W(d)\ge\omega(q)\ge61$ on every admissible residue, and
\[
 K_{10^{13}}-K_{10^9}\le D(10^{13},61)<1.3\times10^{-25}.
\]

For $c>10^{13}$, let $P=2\cdot3\cdot5\cdot7\cdot11\cdot13\cdot17$ and $s=350$.
The reciprocals of the first $350$ primes greater than $17$ sum to less than $0.915$.
Since $\delta>0.18$, $L\ge\sqrt c$ and $0.18\sqrt{10^{13}}(1-0.915)>351\cdot2^7$, every admissible residue satisfies $W(d)\ge\omega(q)\ge351$.
With $z=16$ and $r_p\le2$, Lemma~\ref{lem:prime-reciprocals} yields $\mathbb E[16^{W(d)}]\le\exp(30\sum_{p\le c}1/p)\le e^9(\log c)^{30}$.
It follows that $K_{e^{600}}-K_{10^{13}}\le 2e^{600}16^{-351}e^9\,600^{30}<10^{-70}$.

For $c>e^{600}$, Lemma~\ref{lem:jacobsthal-bounds} yields $L<g(q)\le2^{\omega(q)}\le2^{W(d)}$ on the admissible residues, so $16^{W(d)}>L^4\ge c^2$.
Hence
\[
 \rho_{k,c}\le c^{-2}e^9(\log c)^{30}\le c^{-3/2},
\]
where $9+30\log t\le t/2$ for $t=\log c\ge600$.
For $x=e^{600}$, integral comparison yields $\sum_{c>x}c^{-3/2}\le x^{-3/2}+2x^{-1/2}$, so $K-K_x\le2e^{-900}+4e^{-300}<5e^{-300}$.
Adding the upper bounds on the successive differences to $K_{3000}$ yields $0.16746698455498<K<0.16746698455900$.

\medskip\noindent\textit{An open problem.} Find a structural description of the pairs $(k,c)$ for which $R_{k,c}\ne\varnothing$ and of the residue classes in each nonempty $R_{k,c}$.
For each pair, \eqref{gcd} tests membership in $R_{k,c}$, and \eqref{canonical} shows that distinct offsets yield disjoint sets of orders.
For example, every $n=s^2$ with $s\ge2$ satisfies $B_{n+1}=A_{n+1}$.
Indeed, the pair $(s+1,s)$ has product at least $n+1$, sum $2s+1=A_{n+1}$ and $\gcd(s+1,n)=1$.
The progression for $(1,376)$ in Section~\ref{sec:families} shows that $6\nmid n$ alone does not imply this equality.

\section*{Acknowledgements}
The authors thank Xiao Jiang for his mathematical review and helpful comments on the preliminary manuscript.
This work was supported by the National Natural Science Foundation of China (Grant No.~12671389).

\medskip\noindent\textit{Use of AI-assisted tools.}
A large language model was used as a supplementary research and editorial tool for mathematical exploration, computational verification, and manuscript preparation.
The authors are responsible for the mathematical arguments, computational results, references, and conclusions.


\begin{thebibliography}{10}\small
\bibitem{fouvry} E. Fouvry, Th\'eor\`eme de Brun--Titchmarsh; application au th\'eor\`eme de Fermat, \emph{Invent. Math.} 79 (1985), 383--407.
\bibitem{ft} E. Fouvry and G. Tenenbaum, R\'epartition statistique des entiers sans grand facteur premier dans les progressions arithm\'etiques, \emph{Proc. London Math. Soc.} (3) 72 (1996), 481--514.
\bibitem{gao1} W. Gao, S. Hong, W. Hui, X. Li, Q. Yin and P. Zhao, Representation of zero-sum invariants by sets of zero-sum sequences over a finite abelian group, \emph{Period. Math. Hung.} 85 (2022), 52--71.
\bibitem{gao} W. Gao, S. Hong, W. Hui, X. Li, Q. Yin and P. Zhao, Representation of zero-sum invariants by sets of zero-sum sequences over a finite abelian group II, \emph{J. Number Theory} 241 (2022), 738--760.
\bibitem{jy} X. Jiang and W. Yang, A zero-sum problem related to the max gap of the unit group of the residue class ring, \emph{J. Number Theory} 260 (2024), 198--211.
\bibitem{kanold} H.-J. Kanold, \"Uber eine zahlentheoretische Funktion von Jacobsthal, \emph{Math. Ann.} 170 (1967), 314--326.
\bibitem{newton} T. Newton, Exceptional values of a zero-sum arithmetic invariant, unpublished manuscript.
\bibitem{rosser} J. B. Rosser and L. Schoenfeld, Approximate formulas for some functions of prime numbers, \emph{Illinois J. Math.} 6 (1962), 64--94.
\bibitem{vaughan} R. C. Vaughan, On the order of magnitude of Jacobsthal's function, \emph{Proc. Edinburgh Math. Soc.} (2) 20 (1977), 329--331.
\bibitem{yang} W. Yang, The zero-sum invariant on weak-regular sequences, arXiv:2610.13103v2 (2026).
\bibitem{ziller} M. Ziller, New computational results on a conjecture of Jacobsthal, arXiv:1903.11973v2 (2019).
\end{thebibliography}
\end{document}